\PassOptionsToPackage{centertags}{amsmath}
\documentclass[11pt, reqno]{amsart}
\usepackage{textcmds}
\usepackage[shortlabels]{enumitem}
\usepackage{amsmath, amssymb, amsfonts, amstext, verbatim, amsthm, mathrsfs}
\usepackage{microtype}
\usepackage[all]{xy}
\usepackage[modulo]{lineno}
\usepackage{aliascnt}
\usepackage{xspace}
\usepackage{rotating}
\usepackage[margin=3.25cm]{geometry}
\usepackage{dsfont}
\usepackage{bm}
\usepackage{subfigure}
\usepackage{array}
\usepackage{euscript}
\usepackage[T1]{fontenc}
\usepackage{mathbbol}
\usepackage{nccmath}
\usepackage{marginnote}
\usepackage{stmaryrd}
\usepackage{youngtab}
\usepackage{tikz}
\usepackage{blkarray}
\usepackage{chngcntr}
\usepackage[abs]{overpic}
\usepackage{mathtools}

\usepackage{graphics, graphicx}  

\let\oldtocsection=\tocsection
\let\oldtocsubsection=\tocsubsection

\renewcommand{\tocsection}[2]{\hspace{0em}\oldtocsection{#1}{#2}}
\renewcommand{\tocsubsection}[2]{\hspace{1em}\oldtocsubsection{#1}{#2}}

\usepackage[colorlinks=true,linkcolor=black,citecolor=blue,urlcolor=blue,citebordercolor={0 0 1},urlbordercolor={0 0 1},linkbordercolor={0 0 1}]{hyperref} 

\tikzset{node distance=3cm, auto}

\makeatletter
\def\@secnumfont{\bfseries}
\def\section{\@startsection{section}{1}%
  \z@{.7\linespacing\@plus\linespacing}{.5\linespacing}%
  {\normalfont\Large\bfseries}}
\def\subsection{\@startsection{subsection}{2}%
  \z@{.75\linespacing\@plus.7\linespacing}{-.5em}%
  {\normalfont\large\bfseries}}

  \def\subsubsection{\@startsection{subsubsection}{3}%
  \z@{.75\linespacing\@plus.7\linespacing}{-.5em}%
  {\normalfont\bfseries}}
\makeatother

\newtheorem{thm}{Theorem}
\newtheorem{lemma}[thm]{Lemma}
\newtheorem{prop}[thm]{Proposition}
\newtheorem{cor}[thm]{Corollary}

\newtheorem{remark}[thm]{Remark}

\theoremstyle{remark}
\numberwithin{equation}{section}
 \numberwithin{figure}{section}

\newtheoremstyle{customremark}
{3pt}
{3pt}
{}
{}
{\bfseries}
{.}
{.5em}
{}
\theoremstyle{customremark}
\newtheorem{rmk_no_diamond}[thm]{Remark}
\newenvironment{rmk}{\begin{rmk_no_diamond} } {\hfill$\er$ \end{rmk_no_diamond}}
\newtheorem{example_no_diamond}[thm]{Example}

\newcommand{\er}{{\Diamond}}

\newcommand{\R}{\mathbb{R}}

\makeatletter
\newcommand{\dashover}[2][\mathop]{#1{\mathpalette\df@over{{\dashfill}{#2}}}}
\newcommand{\fillover}[2][\mathop]{#1{\mathpalette\df@over{{\solidfill}{#2}}}}
\newcommand{\df@over}[2]{\df@@over#1#2}
\newcommand\df@@over[3]{%
  \vbox{
    \offinterlineskip
    \ialign{##\cr
      #2{#1}\cr
      \noalign{\kern1pt}
      $\m@th#1#3$\cr
    }
  }%
}
\newcommand{\dashfill}[1]{%
  \kern-.5pt
  \xleaders\hbox{\kern.5pt\vrule height.4pt width \dash@width{#1}\kern.5pt}\hfill
  \kern-.5pt
}
\newcommand{\dash@width}[1]{%
  \ifx#1\displaystyle
    2pt
  \else
    \ifx#1\textstyle
      1.5pt
    \else
      \ifx#1\scriptstyle
        1.25pt
      \else
        \ifx#1\scriptscriptstyle
          1pt
        \fi
      \fi
    \fi
  \fi
}
\newcommand{\solidfill}[1]{\leaders\hrule\hfill}

\newcommand{\oset}[3][0ex]{%
  \mathrel{\mathop{#3}\limits^{
    \vbox to#1{\kern-2\ex@
    \hbox{$\scriptstyle#2$}\vss}}}}

\makeatother

\date{\today}

\title{Every Reeb flow on a closed three-manifold has a Birkhoff section}

\author{Dan Cristofaro-Gardiner}
\address{Mathematics Department, University of Maryland,
College Park, Maryland, USA}
\email{dcristof@umd.edu}

\author{Oliver Edtmair}
\address{School of Mathematics, Institute for Advanced Study,
1 Einstein Drive, Princeton, NJ 08540, USA}
\email{oedtmair@ias.edu}

\begin{document}

\begin{abstract}

We show that every Reeb flow on a closed three-manifold has a Birkhoff section.  This has many applications and we illustrate a few: two or infinitely many Reeb orbits; infinitely many Reeb chords for Legendrians; structural results about zero entropy flows; the classification of Reeb orbit links forcing positive entropy; and Birkhoff sections for every regular compact energy level of the regularized circular planar restricted three-body problem. 

\end{abstract}

\maketitle

\section{Introduction}
\label{sec:introduction}

\subsection{The main theorem}
\label{subsec:main_theorem}

Recall that a {\em contact form} on a closed oriented three-manifold $Y$ is a one-form $\lambda$ such that $\lambda \wedge d \lambda > 0$.  The contact form determines a canonical {\em Reeb vector field} $R$ by the equations 
\[d\lambda(R,\cdot) = 0, \quad \quad \lambda(R) = 1.\]
There is a vast literature (see e.g.
\cite{Hofer1993,HWZ1998,HWZ2003,Taubes2007,CGHR2015,
Irie2015,CDR2023,CGHHL2026})
on the study of three-dimensional Reeb flows.  Over time, more and more
parallels have emerged between results in this case and the case of
area-preserving maps of surfaces.
The aim of this paper is to
show this is in some sense a fully general phenomenon, via a strikingly short construction.  A large part of the rigidity characteristic of low-dimensional symplectic dynamics can be understood from this point of view.  
  
We recall that a
 {\em Birkhoff section} in a three-manifold $Y$ is an immersed compact
surface, embedded away from the boundary and transverse to the flow there, with boundary on periodic orbits, such that every flow
line away from the boundary hits the interior both forwards and backwards in time.  Given a
Birkhoff section $S$, one can study its first return map $P: \operatorname{int}(S) \to \operatorname{int}(S)$, and the dynamics of $P$
encode much of the information of the flow.

\begin{thm}
\label{thm:main}
Every Reeb flow on a closed three-manifold has a Birkhoff section.
\end{thm}

We remark that our proof in fact gives a $\partial$-strong Birkhoff section. See Section~\ref{sec:schwartzman_theory} for the definition.  We also note that in this level of generality, one can not assume that the Birkhoff section is embedded along the boundary: for example, the flow on the quotient $L(5,2)$ of an irrational ellipsoid can not have a Birkhoff section with embedded boundary, since in this case there are only two simple Reeb orbits and no signed combination of their two homology classes is nullhomologous.  Similarly, examples exist (e.g. prequantization bundles) where the minimum genus of any Birkhoff section can be arbitrarily large, by adapting the argument in \cite[Theorem~5.4]{AG2021}. 

\subsubsection*{Historical remarks}\label{subsubsec:historical_remarks}
The study of Birkhoff sections in dynamics has a very long history.  As Birkhoff put it: 
``This fundamental reduction of the dynamical problem to a transformation problem was first effected by Poincar\'e and later, more generally, by myself'' \cite[p.~1]{Birkhoff1920}. He later wrote, ``ce type de r\'eduction est d'une importance th\'eorique tout \`a fait capitale'' \cite[p.~268]{Birkhoff1935}.  Further important contributions were made by many authors \cite{Fuller1965,Fried1983,Brunella1995}, with the work of Schwartzman, Sullivan and Fried \cite{Schwartzman1957,Sullivan1976,Fried1982} most essential to the results here.  Later, Hofer--Wysocki--Zehnder introduced the very influential idea, central to the approach taken here, of finding Birkhoff sections via Gromov's theory of pseudoholomorphic curves \cite{Gromov1985,Hofer1993}.  They proved \cite{HWZ1998} that the flow on the boundary of any smooth compact strictly convex domain in $\mathbb{R}^4$ has a disc-like Birkhoff section and further developed these ideas into a theory of finite energy foliations \cite{HWZ2003}.

Another decisive contribution was made by Colin, Dehornoy, and Rechtman \cite{CDR2023}, who realized that the pseudoholomorphic machinery could be combined with the non-triviality of the ECH $U$-map and the dynamical notion of ``Fried surgery'' \cite{Fried1983} to build ``broken book decompositions''.  Next, \cite{CDHR2024} showed that the existence of broken book decompositions could be combined with the asymptotic cycle approach developed in the Fried-Sullivan-Schwartzman works mentioned above and Irie's work establishing generic equidistribution of periodic orbits \cite{Irie2021} to prove that in fact Birkhoff sections exist $C^{\infty}$-generically; independently, \cite{CM2022} obtained the related result that Kupka--Smale Reeb flows always have Birkhoff sections by combining the Fried surgery approach with further analysis of the dynamics.

In another line of inquiry, the papers \cite{Ghys2009,HS2011,Hryniewicz2012,Hryniewicz2014,HLS2015,HS2016,FrauenfelderKang2016,CGHP2019,Hryniewicz2020,HSS2022,HSW2023,CKMS2025,FlorioHryniewicz2025,AM2025} studied the existence of Birkhoff sections under various hypotheses, showing in particular that one can obtain strong dynamical results without any genericity at all \cite{CGHHL2026}.  Around this time, the question of whether Birkhoff sections always exist appeared in \cite[\S4.6]{CDR2023} (together with the conjecture that they do) and \cite[Question~8.2]{CG2025}.  For more about the history, we refer the reader to the beautiful survey article of Hryniewicz and Salom\~ao~\cite{HS2018}.

The origins of the work of Poincar\'e and Birkhoff on these sections are in the circular planar restricted three-body problem, and so we give as one application the result that every regular compact energy hypersurface for (the regularization of) this system has a Birkhoff section.   

\subsubsection*{Outline of the proof}\label{subsubsec:outline_of_proof} The argument here combines ideas from many of the aforementioned works.  The general idea is as follows.  Let $(Y,\lambda)$ be a closed three-manifold with contact form.  As previously observed in the nondegenerate case by Colin, Dehornoy, and Rechtman \cite[\S3.2]{CDR2023}, the non-triviality of the ECH $U$-map (a very surprising fact that leverages the equivalence of ECH and Seiberg--Witten gauge theory \cite{Taubes2010I,Taubes2010V}) can be used to produce nontrivial pseudoholomorphic currents through any point in the symplectization that does not project to a periodic orbit.  The key new insight here is that by studying currents counted by $U^N$ for a sufficiently high $N$, and leveraging the ECH ``Weyl law'' \cite{CGHR2015}, one can in fact find nontrivial components through any point; this is implemented most effectively by Hutchings' theory of elementary ECH spectral invariants \cite{Hutchings2024}.  The principle that positive density subsets of currents counted by $U^N$ can have much better properties than a current selected by a single application of $U$ has extensive precedent \cite{HT2009,CGHP2019,CGHHL2026,CGP2024}, but the particular use here is to our knowledge quite novel.  Once one has nontrivial components through every point, one can either proceed by Fried surgery or (inspired by \cite{Hryniewicz2020,HSS2022,CDHR2024}) Schwartzman's theory of asymptotic cycles; we choose the latter approach for convenience.  The main remaining difficulty then comes from the fact that currents at degenerate ends can have complicated asymptotics \cite{Siefring2017}.  In fact, this issue is not severe: one can by compactness find a finite sum of currents meeting every flow line in bounded time and truncate it at sufficiently large height; then it is associated to a canonical cohomology class which one can check satisfies the asymptotic cycle criteria.

\begin{rmk}
In its most general form, our proof uses Seiberg--Witten theory, via embedded contact homology (ECH).  However, all that our arguments require as input from the ECH landscape is the sublinear growth $c_k(Y,\lambda) = o(k)$ of the elementary ECH spectral invariants.  As we review, the elementary ECH spectral invariants have a Seiberg--Witten-free definition \cite[Def.~4.1]{Hutchings2024}.  Moreover, in some notable cases,
one can similarly give a Seiberg--Witten-free proof of sublinear growth.
This works, for example, for the case of star-shaped domains in $\mathbb{R}^4$ \cite{Hutchings2022,Hutchings2026}.  One can similarly give a Seiberg--Witten-free proof in the cases of the restricted three-body problem that we discuss, by the following argument.  
In this case, as manifolds with contact structures, each energy hypersurface (after Moser regularization) is either $(\mathbb{R}P^3,\xi_{std})$ with its standard contact structure or the connected sum of two such $(\mathbb{R}P^3,\xi_{std})$ \cite[Cor.~1.5]{AFvKP2012}; moreover, as is well-known \cite[Thm.~1.14]{Hutchings2024}, it suffices to prove sublinear growth for just one contact form for each contact structure.  Now by definition \cite[Def.~5.3]{Hutchings2026}, one can check sublinear growth  on any finite unbranched cover and so we reduce \cite[Lem.~3.1 and Prop.~3.3]{KangRuck2025} to checking sublinear growth for $S^3$ and $S^1 \times S^2$, with their standard contact structures.   In the $S^3$ case the Weyl law for all contact forms is well-known \cite[Thm.~5.9]{Hutchings2026}; in the $S^1 \times S^2$ case, it is well-known that this has a Liouville filling that symplectically embeds
into $\mathbb{R}^4$ \cite[\S\S3--4]{Weinstein1991} and then the Weyl law follows from \cite{Hutchings2022,Hutchings2024}.

\end{rmk}

\subsection{Applications}
\label{subsec:applications}

Theorem~\ref{thm:main} allows one to bring the full force of the literature on surface dynamics into the study of $3$-dimensional Reeb flows, and so we expect it to have many applications. Below we highlight some immediate or nearly immediate corollaries.

\medskip

\subsubsection*{Reeb orbits and Reeb chords}\label{subsubsec:reeb_orbits_and_chords}

For example, Theorem~\ref{thm:main} implies the $2$ or infinity dichotomy for periodic orbits of $3$-dimensional Reeb flows in full generality; see e.g.\ \cite[Cor. 4.8]{CDR2023}.

\begin{cor}
    Any Reeb flow on a closed connected $3$-manifold has either $2$ or infinitely many simple closed periodic orbits.
\end{cor}

The origin of this dichotomy is Franks's theorem stating that an orientation- and area-preserving homeomorphism of $S^2$ has either two or infinitely many periodic orbits \cite{Franks1992,Franks1996}. As anticipated by Hofer and Zehnder \cite[p.~263]{HZ1994}, versions of this dichotomy have played a fruitful role in symplectic dynamics; see for example \cite{Shelukhin2022,CGG2024}.

For Reeb flows in dimension three, Hofer, Wysocki and Zehnder
first established the $2$ or infinity dichotomy for strictly convex hypersurfaces
in $\mathbb{R}^4$ \cite{HWZ1998}. Following a series of advances
\cite{HWZ2003,CGH2016,CGHP2019,CDR2023}, the dichotomy was established for contact forms whose contact structure has torsion first Chern class by \cite{CGHHL2026}. The corollary removes this assumption.  Another AI-assisted proof of the two or infinity dichotomy, via a different method, will appear in \cite{HHLLinprep}.

\medskip

Hutchings and Taubes proved that every Legendrian knot in a closed contact $3$-manifold has a Reeb chord
\cite{HT2011,HT2013}. Combining Theorem~\ref{thm:main} with a result of Colin, Hryniewicz and Rechtman
\cite[Theorem~1.10 and its proof]{CHR2025} yields a Reeb chord analogue of the $2$ or infinity dichotomy.

\begin{cor}
    Let $\lambda$ be a contact form on a closed connected $3$-manifold $Y$, and let $\Lambda \subset (Y,\ker\lambda)$ be a Legendrian knot. If $\Lambda$ has only finitely many geometrically distinct Reeb chords, then the Reeb flow has exactly two simple periodic orbits, $\Lambda$ meets both, and every Reeb chord is contained in one of the two periodic orbits.
\end{cor}

Here two Reeb chords are geometrically distinct if their
images in $Y$ are different.

\medskip

\subsubsection*{The structure of zero entropy Reeb flows}\label{subsubsec:zero_entropy}

By a classical result of Katok~\cite[Theorem 4.1]{Katok1982}, a $3$-dimensional Reeb flow with positive topological entropy has at least exponential growth of simple periodic orbits with respect to period. For this reason, the main case of interest of the $2$ or infinity dichotomy for periodic Reeb orbits is that of zero entropy Reeb flows. 

The surface dynamics literature contains structural results for the dynamics of zero entropy area-preserving diffeomorphisms containing significantly more information than the $2$ or infinity dichotomy for periodic orbits; see for example the work of Franks and Handel~\cite[Theorems 1.2 and 1.4]{FH2012} in the genus zero case, the announced result of Guih\'eneuf, Le Calvez, Passeggi and Tal~\cite[Theorem 21.5]{GuiheneufRotation} covering also surfaces of positive genus, and the work of Colin, Garriga S\`anchez, Hryniewicz and Rechtman (in preparation) \cite{CGHRinprep} establishing Hryniewicz's conjecture \cite[Conj.~1.7]{Albach2025} on orbit growth in the presence of a Birkhoff section.   Theorem~\ref{thm:main} makes it possible to apply these powerful results to all $3$-dimensional Reeb flows of zero entropy.

\medskip

\subsubsection*{Forced entropy}\label{subsubsec:forced_entropy} In a different direction, there is a long history of results saying that the topology of phase space, or of a collection of periodic orbits, can force topological entropy; see Dinaburg~\cite{Dinaburg1971} and Denvir--MacKay~\cite{DenvirMacKay1998} for classical results in the setting of geodesic flows. Starting with the work of
Frauenfelder and Schlenk \cite{FrauenfelderSchlenk2006}, these questions
have been studied extensively in the symplectic dynamics literature; see for example~\cite{MacariniSchlenk2011,Alves2016,AP22,CDR2023}.  

We say that a $3$-manifold is a \emph{graph manifold} if it can be obtained from Seifert fibered spaces by gluing along boundary tori. The following corollary characterizes which smooth link types can occur as periodic orbits in zero-entropy Reeb flows, when the contact structure is not prescribed.

\begin{cor}
    Let $Y$ be a closed orientable $3$-manifold and let $L\subset Y$ be a (possibly empty) link. Then there exists a zero entropy Reeb flow on $Y$ containing $L$ as a set of periodic Reeb orbits if and only if the link exterior $Y\setminus \operatorname{int}\nu(L)$ is a graph manifold.

    Moreover, every Reeb flow of positive entropy contains a link consisting of periodic orbits whose exterior is not a graph manifold. 
\end{cor}

\begin{proof}
    Suppose that $L$ is a link of periodic orbits of a zero entropy Reeb flow. By Theorem~\ref{thm:main} we may choose a $\partial$-strong Birkhoff section. Let $B$ be its binding. Let $\overline{Y}$ be the blowup of $Y$ along the orbits $B\cup L$. The Birkhoff section induces a global cross section for the lifted flow on $\overline{Y}$. By \cite[Theorem 3.1]{AP22}, the flow on $\overline{Y}$ has zero topological entropy. Therefore, the first return map of the global cross section has zero entropy as well. We conclude that its Nielsen--Thurston decomposition does not contain any pseudo-Anosov components. This implies that $\overline{Y}$ is a graph manifold. Gluing back in solid tori at the boundary components corresponding to orbits in $B\setminus L$ shows that the link exterior $Y\setminus \operatorname{int}\nu(L)$ is a graph manifold.

    Conversely, assume that $L$ has graph manifold exterior. Geiges, Hedicke and Sa\u{g}lam proved that every closed orientable graph manifold admits a Bott-integrable Reeb flow, which in particular has vanishing topological entropy \cite[Theorem~1.3 and Section~1.2]{GHS2024}. Their construction can be adapted to yield a Bott-integrable Reeb flow realizing $L$ as periodic orbits. Indeed, subdivide the Seifert-fibered pieces of the link exterior of $L$ into the building blocks of \cite[Section~3]{GHS2024} and also include the solid tori of $\nu(L)$ as separate blocks. Equip each block with the Bott-integrable contact form constructed in \cite[Section~3.2]{GHS2024}. The core of each solid torus component of $\nu(L)$ is a periodic Reeb orbit, and the sewing construction of \cite[Sections~3.3--3.4]{GHS2024} leaves these cores unchanged. Hence, the resulting Bott-integrable Reeb flow on $Y$ realizes $L$ as periodic orbits.
    
    Finally, consider a Reeb flow on $Y$ with positive topological entropy. We choose a $\partial$-strong Birkhoff section $S$, blow up along its binding $B$, and consider the induced global cross section $\overline{S}$ in $\overline{Y}$. The return map $f$ of this cross section has positive entropy. By \cite[pp.~528--529 and Theorem~B.1]{AM2024}, the return map $f$ has a periodic orbit $q \subset \operatorname{int}\overline{S}$, regarded here as a finite set cyclically permuted by $f$, such that the mapping class of $f|_{\overline{S}\setminus q}$ has a pseudo-Anosov component in its Nielsen--Thurston decomposition. Let $Q\subset Y$ be the periodic Reeb orbit corresponding to $q$. Then the link exterior of $L \coloneqq B\cup Q$ is a mapping torus of a map with a pseudo-Anosov component. By Thurston's geometrization theorem for surface bundles, this implies that the link exterior of $L$ has a hyperbolic piece in its JSJ decomposition. In particular, it is not a graph manifold.
\end{proof}

\subsubsection*{The restricted three-body problem}\label{subsubsec:three_body_application}

Our next application returns to the original setting of the work of Poincar\'e and Birkhoff on what are now called Birkhoff sections~\cite{Poincare1912,Birkhoff1915,Birkhoff1917,Birkhoff1935}.

\begin{thm}
\label{thm:3body}
Any compact component of a regular energy hypersurface of the Moser-regularized planar circular restricted three-body problem is contact-type.  In particular, all such energy levels have Birkhoff sections.  
\end{thm}

The contact-type property was previously established for various ranges
of energies and mass ratios \cite{AFvKP2012,KangRuck2025,KR2026,LS2026},
as was the existence of Birkhoff sections
\cite{Conley1963,McGehee1969,Kummer1979,AFFHvK2012,LS2025,LS2026}.
The Hamiltonian for the problem has four distinct critical values
(or three, in the case of equal masses), and our result applies
precisely to the compact components of the regularized energy
hypersurfaces for regular energy levels below the second critical
value. It is instructive to compare our result to an influential
conjecture due to Birkhoff \cite[p.~328]{Birkhoff1915}, which asserts
the existence of disc-like Birkhoff sections for the
bounded components below the first critical value, after
Levi-Civita regularization.
(For recent progress on Birkhoff's conjecture, see \cite{LS2025,LS2026}.)
While our Birkhoff sections can have positive genus,
a simple topological argument shows that between the first and
second critical values, disc-like Birkhoff sections
cannot exist; see also \cite[\S2]{AFFHvK2012}.

We give the proof of Theorem~\ref{thm:3body} in Section~\ref{sec:three_body_problem}.

\subsection{Artificial intelligence}
\label{subsec:artificial_intelligence}

The research here was heavily aided by Astra 6.2.  The writing is the authors', though we sometimes used AI tools to help with optimizing wording.  We also used AI tools for proofreading, references, and auditing arguments.  

The general idea behind the prompting was to see if by combining the arguments in \cite{CDR2023,CDHR2024,CGHHL2026}, one could prove that there is always a Birkhoff section.  Our feeling is that the decisive contribution from Astra, for us at least, was the trick of finding nontrivial curves through points on Reeb orbits by applying the Weyl law; see the proof of Theorem~\ref{thm:non_cylinder_curve_through_every_point}.

Astra 6.2 was also crucial for the application to the restricted three-body problem (Section~\ref{sec:three_body_problem}).    
The original output by Astra has been
completely
rewritten by the authors, with the goal of optimizing clarity of exposition.
More details about specific prompts are available upon request.

\subsection{Organization of the paper}
\label{subsec:organization}

The rest of the paper gives the proof of our result on Birkhoff sections, following the outline in the introduction.  After reviewing the preliminaries from the Schwartzman--Fried--Sullivan theory in Section~\ref{sec:schwartzman_theory}, we construct the necessary pseudoholomorphic curves in Section~\ref{sec:pseudoholomorphic_curve_input} and then extract the needed cohomology class and prove the theorem in Section~\ref{sec:proof_of_main_theorem}.   The final section, Section~\ref{sec:three_body_problem}, gives the proof of the application to the three-body problem.

\subsection{Acknowledgements}

This paper was written while the authors were at the Institute for Advanced Study.    We thank the IAS for their generous support;  O.E. also acknoweldges the support of an anonymous donor during the 2026--2027 academic year.  We also thank the IAS for access to ChatGPT Astra, which was used as detailed above.  D.C-G thanks the NSF for their support under agreement DMS-2238091.  O.E. is supported by a Clay Research Fellowship. 

We also thank Hui Liu, Michael Hutchings, Umberto Hryniewicz, Vincent Colin, Ana Rechtman, Helmut Hofer, and Marco Mazzucchelli for very helpful comments.

\section{Preliminaries on Schwartzman--Fried--Sullivan theory}
\label{sec:schwartzman_theory}

In this section, we recall Schwartzman's criterion for the existence of global cross sections and review how it applies to Birkhoff sections after blowing up periodic orbits; see also~\cite[\S~7, pp.~280--282]{Schwartzman1957}, \cite[Theorem~II.27]{Sullivan1976}, and~\cite{Fried1982, Hryniewicz2020, CDHR2024}.

\medskip

Let $M$ be a compact manifold with boundary. Let $R$ be a nowhere vanishing vector field on $M$ tangent to the boundary. Let $\varphi^t$ be the flow generated by $R$. A \emph{global cross section} is a compact embedded hypersurface $S \subset M$ such that $S \cap \partial M = \partial S$, the intersection is transverse, the flow $\varphi^t$ is transverse to $S$, and every flow line meets $S$ infinitely often both forward and backward in time.

One can test the existence of a global cross section using invariant probability measures $\mu$ of $\varphi^t$. Given such a measure $\mu$, its \emph{asymptotic cycle} $c_\mu \in H_1(M;\mathbb{R})$ is characterized by the identity
\begin{equation*}
    \langle c_\mu , [\beta] \rangle = \int_M \beta(R) \, d\mu
\end{equation*}
for every closed $1$-form $\beta$. If the measure $\mu$ is ergodic, then the asymptotic cycle $c_\mu$ can be described geometrically as follows. Let $p \in M$ be a recurrent point whose forward orbit equidistributes with respect to $\mu$. Let $T_n\to +\infty$ be a sequence of recurrence times with $\varphi^{T_n}(p) \to p$. Let $\gamma_n$ be the loop obtained by closing the flow line segment from $p$ to $\varphi^{T_n}(p)$ via a short arc. Then
\begin{equation*}
    c_\mu = \lim_{n\to \infty} \frac{[\gamma_n]}{T_n}.
\end{equation*}

The \emph{Schwartzman criterion} states that a cohomology class $z \in H^1(M;\mathbb{R})$ can be represented by a closed $1$-form $\beta$ satisfying $\beta(R)>0$ everywhere if and only if $\langle c_\mu, z\rangle >0$ for every invariant probability measure $\mu$. In particular, for integral classes $z \in H^1(M;\mathbb{Z})$ this means that $z$ is Poincar\'e dual to a global cross section if and only if $\langle c_\mu, z\rangle >0$ for every such $\mu$. We remark that it suffices to test positivity of $\langle c_\mu, z\rangle$ for ergodic measures $\mu$.

\medskip

Now let $Y$ be a closed orientable $3$-manifold. Again we equip $Y$ with a nowhere vanishing vector field $R$ generating a flow $\varphi^t$. A \emph{Birkhoff section} for the flow $\varphi^t$ is a compact immersed surface $S$ in $Y$ such that the boundary of $S$ covers a finite collection $P$ of simple periodic orbits, the interior of $S$ is embedded in $Y\setminus P$ and transverse to $R$, and every flow line in $Y\setminus P$ intersects $S$ infinitely often forward and backward in time. The collection $P$ of periodic orbits is called the \emph{binding}.

Consider the real blowup $\overline{Y}$ of $Y$ along $P$. It is obtained by replacing each point $p \in P$ by the circle of rays in $T_pY/\langle R_p\rangle$. Each periodic orbit $\gamma$ in $P$ corresponds to a boundary torus $\mathbb{T}_\gamma$ of $\overline{Y}$. The flow $\varphi^t$ naturally lifts to a smooth flow $\overline{\varphi}^t$ on $\overline{Y}$. On a boundary torus $\mathbb{T}_\gamma$, the flow $\overline{\varphi}^t$ is given by the natural action of the linearized flow $d\varphi^t$ along $\gamma$ on rays in $TY/\langle R\rangle$.

A Birkhoff section $S$ with binding $P$ naturally lifts to an immersed surface $\overline{S}$ in the blowup $\overline{Y}$ with boundary $\partial\overline{S}$ contained in the boundary $\partial \overline{Y}$. Note that the surface $\overline{S}$ is not necessarily a global cross section for the flow $\overline{\varphi}^t$: it need neither be embedded in $\overline{Y}$ nor be transverse to the flow $\overline{\varphi}^t$ on $\partial \overline{Y}$. We say that the Birkhoff section $S$ is \emph{$\partial$-strong} if the lift $\overline{S}$ is an embedded global cross section for the flow $\overline{\varphi}^t$.

Conversely, suppose we start with a global cross section $\overline{S} \subset \overline{Y}$ in the blowup $\overline{Y}$ along some finite set of periodic orbits $P \subset Y$. After isotoping the surface $\overline{S}$ near the boundary of $\overline{Y}$, we can assume that each boundary circle of $\overline{S}$ either projects to a cover of a periodic orbit in $P$ or to a single point on an orbit in $P$. After collapsing each boundary circle which projects to a single point, this yields a $\partial$-strong Birkhoff section $S$ with binding contained in $P$, possibly strictly. For details of this boundary modification and blowdown, see~\cite[Appendix~A.3]{CDHR2024}.

We therefore arrive at the following criterion for the existence of a $\partial$-strong Birkhoff section: Given a finite collection $P$ of periodic orbits, there exists a $\partial$-strong Birkhoff section with binding contained in $P$ if and only if there exists a cohomology class $z \in H^1(\overline{Y};\mathbb{Z})$ on the blowup $\overline{Y}$ of $Y$ along $P$ such that $\langle c_\mu, z\rangle>0$ for every ergodic invariant probability measure of the lifted flow on $\overline{Y}$.

\section{The pseudoholomorphic curve input}\label{sec:pseudoholomorphic_curve_input}

The key input in our construction of Birkhoff sections is an existence result for pseudoholomorphic curves in the symplectization of closed contact $3$-manifolds. We obtain these curves from embedded contact homology (ECH), through Hutchings's elementary spectral invariants $c_k(Y,\lambda)$ introduced in~\cite{Hutchings2024}, building on ideas of McDuff and Siegel \cite{MS2024}. Informally, given a contact form $\lambda$ on a closed $3$-manifold $Y$ and a positive integer $k$, the spectral invariant $c_k(Y,\lambda) \in \mathbb{R}_{>0}$ gives an upper bound on the energy needed to find a pseudoholomorphic curve in the symplectization $\mathbb{R}\times Y$ through any $k$ prescribed points.

The philosophy behind the elementary spectral invariants is to separate proofs of applications of ECH into two steps: using ECH to prove that suitable pseudoholomorphic curves exist, and then using those curves to draw geometric or dynamical conclusions. Finiteness of $c_k(Y,\lambda)$ amounts to an existence statement for pseudoholomorphic curves. For general contact $3$-manifolds, ECH is the primary known technique to establish this finiteness.

For our purposes, the key property of the elementary spectral invariants is the Weyl law \cite[Theorem~1.19]{Hutchings2024}:
\begin{equation*}
    \lim_{k\to\infty}\frac{c_k(Y,\lambda)^2}{k}
    = 2\operatorname{vol}(Y,\lambda),
    \qquad
    \operatorname{vol}(Y,\lambda)=\int_Y\lambda\wedge d\lambda.
\end{equation*}
Hutchings proves the inequality ``$\leq$'' in this formula using the ECH volume theorem of Cristofaro-Gardiner, Hutchings, and Ramos~\cite[Theorem~1.3]{CGHR2015}. We use only the consequence that $c_k(Y,\lambda)=o(k)$: one can find pseudoholomorphic curves with $k$ point constraints and energy growing sublinearly in $k$.

\subsection{Preliminaries on pseudoholomorphic currents}
\label{subsec:prelim_pseudoholomorphic_currents}

It will be convenient for us to use the language of pseudoholomorphic currents. We briefly recall some basic definitions and facts. For more details, see Hutchings~\cite[\S~3.1]{Hutchings2014}. Let $(X,J)$ be an almost complex $4$-manifold. A subset $C\subset X$ is called an \emph{irreducible $J$-holomorphic subvariety} if it is the image of a nonconstant proper $J$-holomorphic map $u : \Sigma \to X$, where $\Sigma$ is a connected Riemann surface without boundary. A \emph{$J$-holomorphic current} is a locally finite sum $\mathcal{C} = \sum_i m_i C_i$, where the $C_i$ are distinct irreducible $J$-holomorphic subvarieties and $m_i \in \mathbb{Z}_{>0}$ are positive integer multiplicities.

In addition to existence results coming from ECH, two well-known facts
about pseudoholomorphic currents in dimension four will be essential. The first is \emph{positivity of intersections}: two irreducible $J$-holomorphic subvarieties which are not identical have isolated intersections, each with positive local intersection number. This property goes back to Gromov~\cite[\S~2.1.C$_2$]{Gromov1985}; see also McDuff~\cite{McDuff1991}~\cite[Theorem~2.1.1]{McDuff1994} and Micallef--White~\cite{MW1995}.

The second is \emph{Taubes's compactness theorem} \cite[Proposition~3.8 and Definition~3.1]{Taubes1998} for pseudoholomorphic currents. Suppose that $(\omega_n,J_n)$ is a sequence of compatible pairs of symplectic and almost complex structures on $X$. Assume that $(\omega_n,J_n)$ converges smoothly on compact sets to a compatible pair $(\omega,J)$. Then a sequence of $J_n$-holomorphic currents $\mathcal{C}_n$ with uniformly bounded total $\omega_n$-area $\int_{\mathcal{C}_n} \omega_n$ has a subsequence converging
to a $J$-holomorphic current $\mathcal{C}$, both weakly as currents and locally in support. Taubes's compactness theorem assumes no bound on the topology of the domains.

\medskip

Let $(Y,\xi)$ be a closed contact $3$-manifold, and let $\lambda$ be a contact form defining $\xi$. We equip the symplectization $\mathbb{R}\times Y$ with an \emph{admissible} almost complex structure $J$. This means that $J$ is invariant under translations along the $\mathbb{R}$ factor, leaves $\xi$ invariant and rotates positively with respect to $d\lambda$, and $J \partial_s = R$. Here $s$ is the coordinate of the $\mathbb{R}$ factor and $R$ is the Reeb vector field induced by $\lambda$.

Let $\mathcal{C}$ be a $J$-holomorphic current in the symplectization $\mathbb{R}\times Y$. The \emph{energy} of $\mathcal{C}$ is defined by
\begin{equation*}
    E^+_\lambda(\mathcal{C}) \coloneqq \sup_\chi \int_{\mathcal{C}} d(\chi(s)\lambda) \in [0,\infty],
\end{equation*}
where the supremum ranges over nondecreasing smooth functions $\chi : \mathbb{R}\to [0,1]$ which are equal to $0$ for $s \ll 0$ and equal to $1$ for $s \gg 0$. Note that since $d\lambda$ and $ds\wedge\lambda$ are nonnegative on $J$-complex lines, we have
\begin{equation*}
    0\leq \int_{\mathcal C}d\lambda \leq E_\lambda^+(\mathcal C).
\end{equation*}
We say that $\mathcal{C}$ is a \emph{finite-energy current} if $E_\lambda^+(\mathcal{C})$ is finite.

Suppose now that $\mathcal C$ has finite energy, and let $s_n\to\pm\infty$. After passing to a subsequence, the translates of $\mathcal C$ by $-s_n$ converge, both weakly as currents and locally in support, to a sum $\sum_i m_i[\mathbb R\times\gamma_i]$ of trivial cylinders over simple periodic Reeb orbits $\gamma_i$; compare Hutchings~\cite[proof of Lemma~5.11(a)]{Hutchings2014}.

In general, the limiting orbit set $\alpha = \{(\gamma_i,m_i)\}$ may depend on the choice of subsequence; see Siefring~\cite[Theorem~1.1]{Siefring2017} for examples. However, the total action $\mathcal{A}(\alpha) = \sum_i m_i\mathcal{A}(\gamma_i)$ does not. Here the action of a Reeb orbit $\gamma$ is given by $\mathcal{A}(\gamma)=\int_\gamma\lambda$. This agrees with the period of $\gamma$. We have
\begin{equation*}
    \mathcal{A}(\alpha) =
    \begin{cases}
        E_\lambda^+(\mathcal{C}) & \text{if $s_n \to +\infty$}\\
        E_\lambda^+(\mathcal{C}) - \int_{\mathcal{C}} d\lambda & \text{if $s_n \to -\infty$.}
    \end{cases}
\end{equation*}

Let us point out the following consequence of the above description of the asymptotics of $\mathcal{C}$. Let $Q\subset Y$ be the union of the simple periodic
Reeb orbits of action at most $E_\lambda^+(\mathcal C)$. This defines a closed subset of $Y$ invariant under the Reeb flow. It follows from the above description of the asymptotics of $\mathcal{C}$ that for every open neighborhood $V$ of $Q$ there exists a compact subset of $\mathbb{R}\times Y$ such that $\mathcal{C}$ is contained in $\mathbb{R}\times V$ outside this compact set. In other words, the current $\mathcal{C}$ approaches $Q$ near $\{\pm\infty\}\times Y$.

\subsection{Pseudoholomorphic currents everywhere}
\label{subsec:pseudoholomorphic_currents_everywhere}

The next statement makes precise the informal statement that $c_k(Y,\lambda)$ bounds the energy needed to guarantee a pseudoholomorphic curve with $k$ point constraints.

\begin{prop}
\label{prop:curves_through_k_points}
    Let $\lambda$ be a contact form on a closed $3$-manifold $Y$. Let $J$ be an arbitrary admissible almost complex structure on the symplectization $\mathbb{R}\times Y$. Let $k$ be a positive integer, and let $P\subset \mathbb{R}\times Y$ be a collection of $k$ points. Then there exists a finite-energy $J$-holomorphic current $\mathcal{C}$ in $\mathbb{R}\times Y$ passing through all points in $P$ and with energy
    \begin{equation*}
        E_\lambda^+(\mathcal{C}) \leq c_k(Y,\lambda).
    \end{equation*}
\end{prop}

\begin{proof}
    Choose nondegenerate contact forms $\lambda_n$ defining the same cooriented contact structure as $\lambda$ and converging smoothly to $\lambda$. For each $n$, choose a $\lambda_n$-admissible almost complex structure $J_n$ so that $J_n\to J$ smoothly. It is immediate from the definition of the elementary spectral invariants in~\cite[Definitions 3.1 and 4.1]{Hutchings2024} that there exists a sequence of finite-energy $J_n$-holomorphic currents $\mathcal{C}_n$ in $\mathbb{R}\times Y$ passing through $P$ and with energy bounded by
    \begin{equation*}
        E_{\lambda_n}^+(\mathcal{C}_n) < c_k(Y,\lambda_n) + 1/n.
    \end{equation*}
    By the $C^0$-continuity property~\cite[Theorem~1.14]{Hutchings2024}, $c_k(Y,\lambda_n)\to c_k(Y,\lambda)$. By Taubes's compactness theorem, we may choose a subsequence such that $\mathcal{C}_n$ converges to a finite-energy $J$-holomorphic current $\mathcal{C}$, both as currents and in support. Convergence of the supports implies that $\mathcal{C}$ passes through $P$. By lower semicontinuity of the energy,
    \[
        E_\lambda^+(\mathcal{C}) \leq \liminf_{n\to\infty} E_{\lambda_n}^+(\mathcal{C}_n) \leq c_k(Y,\lambda),
    \]
    as desired.
\end{proof}

Proposition~\ref{prop:curves_through_k_points} above in particular implies that there exists a finite-energy $J$-holomorphic current through any point $p$ in the symplectization $\mathbb{R}\times Y$ of a contact manifold $(Y,\lambda)$. This fact is a crucial ingredient for the construction of a broken book decomposition adapted to a Reeb flow given by Colin, Dehornoy, and Rechtman in~\cite{CDR2023}.

If $p$ lies on the trivial cylinder $\mathbb{R}\times \gamma$ over a periodic Reeb orbit $\gamma$, then it might a priori happen that the trivial cylinder $\mathbb{R}\times \gamma$ is the only irreducible finite-energy $J$-holomorphic current passing through $p$. The difficulty of ruling out this possibility is the main reason the broken book construction in~\cite{CDR2023} does not yield a Birkhoff section in general. The key insight of our work is that the Weyl law for $c_k(Y,\lambda)$ can be used to prove that hypothetical bad points on orbit cylinders $\mathbb{R}\times \gamma$ which do not lie on any other irreducible finite-energy $J$-holomorphic current do in fact not exist.

\begin{thm}
\label{thm:non_cylinder_curve_through_every_point}
    Let $\lambda$ be a contact form on a closed $3$-manifold $Y$. Let $J$ be an arbitrary admissible almost complex structure on the symplectization $\mathbb{R}\times Y$. Then for every point $p \in \mathbb{R}\times Y$ there exists an irreducible finite-energy current $\mathcal{C}$ which is not a trivial cylinder over a periodic orbit and which passes through $p$.
\end{thm}

\begin{proof}
    Let $p \in \mathbb{R}\times Y$. If $p$ does not lie on a trivial cylinder over a periodic Reeb orbit, the assertion of the theorem is an immediate consequence of Proposition~\ref{prop:curves_through_k_points}. Indeed, pick a finite-energy $J$-holomorphic current passing through $p$ and retain a single irreducible component containing $p$. Since $p$ does not lie on a trivial cylinder, this irreducible component cannot be a trivial cylinder.

    Suppose now that $p$ lies on the trivial cylinder $\mathbb{R}\times \gamma$ over a simple periodic Reeb orbit $\gamma$ of action $\mathcal{A}(\gamma)$. By the sublinear growth of the spectral invariants $c_k(Y,\lambda)$, we may pick a positive integer $k$ such that $k\mathcal{A}(\gamma) > c_k(Y,\lambda)$. By the Nijenhuis--Woolf theorem~\cite{NW1963}, we may choose a local $J$-holomorphic disc $\Delta$ centered at $p$ and tangent to the contact structure there. For each $n$, choose a set $P_n\subset\Delta$ of $k$ distinct points, all tending to $p$ as $n\to\infty$. By Proposition \ref{prop:curves_through_k_points} we can find a sequence of finite-energy $J$-holomorphic currents $\mathcal{C}_n$ passing through $P_n$ and satisfying $E_\lambda^+(\mathcal{C}_n) \leq c_k(Y,\lambda)$.
    
    By Taubes's compactness theorem, a subsequence of $\mathcal{C}_n$ converges to a $J$-holomorphic current $\mathcal{C}$ passing through $p$ and with energy at most $c_k(Y,\lambda)$. It remains to show that there is an irreducible component of $\mathcal{C}$ through $p$ which is not the trivial cylinder $\mathbb{R}\times \gamma$, and this is the key point. Assume the opposite, i.e.\ that the only component of $\mathcal{C}$ containing $p$ is $\mathbb{R}\times \gamma$, with some positive multiplicity $m>0$. Choose a closed subdisc $D\subset\Delta$ centered at $p$ so small that it meets $\mathcal{C}$ only at $p$. Since $D$ is transverse there to the trivial cylinder of multiplicity $m$, we have $\mathcal{C}\cdot D=m$. By convergence of the supports, $\mathcal{C}_n$ avoids a neighborhood of $\partial D$ for all large $n$, so the local intersection number is stable under current convergence. Hence $\mathcal{C}_n\cdot D=m$ for all large $n$. On the other hand, $D$ eventually contains all $k$ marked points, each contributing positively, so $m\geq k$. Hence $E_\lambda^+(\mathcal{C}) \geq k \mathcal{A}(\gamma)$, which contradicts the above inequalities $E_\lambda^+(\mathcal{C}) \leq c_k(Y,\lambda) < k\mathcal{A}(\gamma)$.
\end{proof}

\begin{remark}
We point out that the idea of colliding point constraints on a local divisor has appeared in a different context in McDuff--Siegel~\cite[proof of Lemma~4.1.2]{McDuffSiegel2021}.
Related arguments using positivity of intersections to rule out
certain limits of pseudoholomorphic curves appear in the literature
on feral curves; see \cite{FishHofer2023,Prasad2026}.
\end{remark}

Let us conclude this section by stating a useful consequence of Theorem~\ref{thm:non_cylinder_curve_through_every_point}. By a cylinder over an open time-one flow line segment we mean a parametrized strip of the form
\[
    \mathbb{R}\times(0,1)\longrightarrow\mathbb{R}\times Y,\qquad (s,t)\longmapsto(s,\varphi^t(q)),
\]
for some $q\in Y$, where $\varphi^t$ denotes the Reeb flow.

\begin{cor}
\label{cor:current_intersecting_all_time_1_segments}
    Let $\lambda$ be a contact form on a closed $3$-manifold $Y$. Let $J$ be an arbitrary admissible almost complex structure on the symplectization $\mathbb{R}\times Y$. Then there exists a finite-energy $J$-holomorphic current $\mathcal{C}$ in $\mathbb{R}\times Y$, with no trivial cylinder components, such that the cylinder over every open time-one flow line segment intersects $\mathcal{C}$.
\end{cor}

\begin{proof}
   By Theorem~\ref{thm:non_cylinder_curve_through_every_point}, we have for each $p \in Y$ an irreducible finite-energy $J$-holomorphic current $\mathcal{C}_p$ passing through $(0,p)$ which is not a trivial cylinder. For $q\in Y$, write $\mathcal{T}_q$ for the strip $(s,t)\mapsto(s,\varphi^t(q))$ with $-1/2<t<1/2$. Let $U_p$ be the set of points $q$ for which $\mathcal{T}_q$ intersects $\mathcal{C}_p$. Since $\mathcal{C}_p$ is not a trivial cylinder, intersection points between $\mathcal{T}_q$ and $\mathcal{C}_p$ are isolated and have positive multiplicity. Such an intersection persists under small perturbations of $q$, so $U_p$ is open.

    Since $p \in U_p$, these sets form an open cover of $Y$. By compactness, we may pick a finite subcover $\lbrace U_{p_i} \rbrace$. Taking $\mathcal{C} = \sum \mathcal{C}_{p_i}$ proves the corollary.
\end{proof}

\section{Proof of the main theorem}
\label{sec:proof_of_main_theorem}

Let $\lambda$ be an arbitrary contact form on a closed $3$-manifold $Y$. Our goal is to construct a $\partial$-strong Birkhoff section for the flow $\varphi^t$ generated by the Reeb vector field $R$ induced by $\lambda$.

Let $J$ be an admissible almost complex structure on the symplectization $\R\times Y$. By Corollary~\ref{cor:current_intersecting_all_time_1_segments}, there exists a finite-energy $J$-holomorphic current $\mathcal C$ in $\R\times Y$ without trivial cylinder components which intersects the cylinder over every open time-one flow line segment. Fix such a current $\mathcal C$.

\begin{remark}
If we knew that the current $\mathcal C$ had cylindrical ends with exponential convergence to periodic orbit cylinders near $\{\pm \infty\}\times Y$, we could use $\mathcal C$ directly to construct a Birkhoff section by projecting to $Y$ and performing Fried surgery as in~\cite{CDR2023}. However, without any assumptions on $\lambda$, exponential convergence to orbit cylinders can fail, and in fact ends of $\mathcal C$ need not even have unique asymptotic orbits; see~\cite{Siefring2017}. We therefore truncate $\mathcal C$ before projecting it to $Y$.
\end{remark}

Choose sequences $s_n^\pm\to\pm\infty$ of regular values of the height function on the curves comprising $\mathcal C$. As reviewed in Section~\ref{sec:pseudoholomorphic_curve_input}, after passing to subsequences, the translates of $\mathcal C$ by $-s_n^\pm$ converge to finite unions of trivial cylinders with multiplicities. Denote the corresponding orbit sets by $\alpha^\pm$, and let $P\subset Y$ be the union of their underlying simple closed Reeb orbits. We will show that there exists a $\partial$-strong Birkhoff section with binding contained in $P$. Let $\overline Y$ be the blowup of $Y$ along the closed orbits $P$. By the Schwartzman criterion reviewed in Section~\ref{sec:schwartzman_theory}, it suffices to construct a cohomology class $z \in H^1(\overline{Y};\mathbb{Z})$ which pairs positively with the asymptotic cycle $c_\mu$ of any ergodic invariant probability measure $\mu$ of the lifted flow $\overline{\varphi}^t$ on $\overline Y$.

Let $N_n$ be a shrinking sequence of tubular neighborhoods of $P$ such that the projections of both slices $\mathcal C \cap (\{s_n^\pm\} \times Y)$ are contained in $N_n$ for $n$ sufficiently large. Projecting the truncated current $\mathcal C \cap ([s_n^-,s_n^+]\times Y)$ via $\pi_Y:\R\times Y\to Y$ gives a relative homology class in $H_2(Y,N_n;\mathbb{Z}) \cong H_2(\overline Y, \partial \overline Y;\mathbb{Z})$. Let $z_n \in H^1(\overline{Y};\mathbb{Z})$ denote the Poincar\'e dual class. We will see that for $n$ sufficiently large, the class $z_n$ pairs positively with all asymptotic cycles of invariant probability measures on $\overline{Y}$.

\medskip

As in Section~\ref{sec:pseudoholomorphic_curve_input}, let $Q\subset Y$ be the union of the simple periodic Reeb orbits of action at most $E_\lambda^+(\mathcal C)$. This defines a closed invariant subset of $Y$ containing $P$. Set $U \coloneqq Y \setminus Q$. In the following, we will often identify $Y\setminus P$ with $\overline{Y} \setminus \partial \overline{Y}$. In particular, we will also regard $U$ as an open subset of $\overline{Y}$.

Each ergodic invariant probability measure $\mu$ on $\overline{Y}$ falls into exactly one of the following three groups:
\begin{enumerate}
    \item $\operatorname{supp}(\mu)$ is a single periodic orbit in $Q\setminus P$.
    \item $\mu(U) = 1$.
    \item $\operatorname{supp}(\mu)$ is contained in a boundary torus of $\overline{Y}$.
\end{enumerate}
For each of these three groups we will show that, for sufficiently large $n$, the class $z_n$ evaluates positively on the asymptotic cycle of any measure from that group.

\medskip

We begin with the first group. This case boils down to showing that, for $n$ large enough, the pairing $\langle \gamma, z_n\rangle$ is positive for every simple periodic orbit $\gamma$ in $Q\setminus P$. The uniform bound on the period of such orbits implies that the set of their free homotopy classes in $\overline{Y}$, and hence their homology classes in $H_1(\overline{Y};\mathbb{Z})$, is finite. Fix a finite collection $\Gamma$ of simple periodic orbits in $Q\setminus P$ representing these finitely many homology classes. For $n$ sufficiently large, each orbit $\gamma \in \Gamma$ is disjoint from the tubular neighborhood $N_n$ of $P$. The pairing $\langle\gamma, z_n\rangle$ is therefore given by the signed intersection count between $\gamma$ and $\pi_Y(\mathcal C \cap ([s_n^-,s_n^+]\times Y))$, which further agrees with the signed intersection count between $\R\times \gamma$ and $\mathcal C \cap ([s_n^-,s_n^+]\times Y)$. Since $\mathcal C$ intersects the cylinder over every open time-one flow line segment, it in particular intersects each cylinder $\R\times \gamma$ for $\gamma \in \Gamma$. For $n$ sufficiently large, the same is true for the truncated current $\mathcal C \cap ([s_n^-,s_n^+]\times Y)$. By positivity of intersections of pseudoholomorphic curves, each intersection point counts positively, implying that $\langle \gamma, z_n\rangle$ is strictly positive for all $\gamma \in \Gamma$. This further implies positivity of $\langle \gamma,z_n\rangle$ for all periodic orbits $\gamma$ in $Q\setminus P$ and therefore concludes the case of measures from the first group.

\medskip

Next, we turn to the second group. As observed in Section~\ref{subsec:prelim_pseudoholomorphic_currents}, the current $\mathcal C$ approaches $\R \times Q$ near $\{\pm \infty\} \times Y$. Hence $\mathcal C\cap(\R\times U)$ projects properly to $U$. Its image is therefore closed in $U$, and its pushforward is a locally finite integral $2$-cycle in $U$. The Poincar\'e dual of this cycle is a class $z_U\in H^1(U;\mathbb{Z})$ whose value on a loop in $U$ is given by the signed intersection count with the cycle.

We claim that the restriction $z_n|_U$ stabilizes to $z_U$ for sufficiently large $n$. Indeed, since $H^1(\overline{Y};\mathbb{Z})$ is finitely generated, the classes $z_U$ and $z_n|_U$ are contained in a common finitely generated subgroup $V$ of $H^1(U;\mathbb{Z})$. Fix a finite collection $\Sigma$ of $1$-cycles in $U$ such that equality of two classes in $V$ can be tested by evaluation on all cycles in $\Sigma$. For sufficiently large $n$, the cycles in $\Sigma$ are disjoint from the tubular neighborhood $N_n$ and from the projection $\pi_Y(\mathcal C \setminus ([s_n^-,s_n^+]\times Y))$ of the ends of the current $\mathcal C$. For $\sigma \in \Sigma$, we can therefore compute $\langle \sigma, z_n\rangle$ by counting intersections of $\sigma$ with $\pi_Y(\mathcal C \cap (\R\times U))$. Thus $\langle \sigma, z_n\rangle=\langle \sigma, z_U \rangle$, which concludes the proof of the claim.

Now suppose that $n$ is large enough that $z_n|_U = z_U$ and let $\mu$ be an ergodic measure in the second group. We show that $z_n$ pairs positively with the asymptotic cycle of $\mu$. Pick a recurrent, Birkhoff generic point $p\in U$ for $\mu$. Since its orbit meets $\pi_Y(\mathcal C)$ only at isolated times, a small time shift ensures that $p\notin\pi_Y(\mathcal C)$. Let $T_\nu \to +\infty$ be a sequence of return times with $\varphi^{T_\nu}(p) \to p$. Let $\gamma_\nu$ be the loop in $U$ obtained by closing up the flow line segment $\beta_\nu$ from $p$ to $\varphi^{T_\nu}(p)$ by a short arc $\delta_\nu$. Then $T_\nu^{-1}[\gamma_\nu]$ converges to the asymptotic cycle $c_\mu \in H_1(\overline{Y};\mathbb{R})$ of $\mu$. Since $\pi_Y(\mathcal{C}\cap (\mathbb{R}\times U))$ is closed in $U$ and does not contain $p$, we may choose the short closing arc $\delta_\nu$ disjoint from it for all sufficiently large $\nu$. The pairing $\langle \gamma_\nu,z_n\rangle = \langle \gamma_\nu,z_U\rangle$ is therefore given by the signed intersection count between the length-$T_\nu$ flow line segment $\beta_\nu$ and $\pi_Y(\mathcal C \cap (\R\times U))$. Equivalently, it is given by the signed intersection count between $\R\times \beta_\nu$ and $\mathcal C$. For each integer $0\leq j<\lfloor T_\nu\rfloor$, the restriction of this parametrized strip to $j<t<j+1$ intersects $\mathcal C$. These intervals are disjoint and each contributes at least one positive intersection, even if the trajectory passes through the same point more than once. Thus the signed intersection count is at least $\lfloor T_\nu\rfloor$. It follows that
\begin{equation*}
    \langle c_\mu, z_n\rangle = \lim_{\nu\to \infty} \langle T_\nu^{-1}\gamma_\nu,z_n\rangle \geq \lim_{\nu\to \infty} T_\nu^{-1}\lfloor T_\nu\rfloor = 1.
\end{equation*}
In particular, the class $z_n$ pairs positively with the asymptotic cycle of $\mu$.

\medskip

Finally, we consider ergodic measures in the third group. Each such measure is supported on the boundary torus $\mathbb{T}_\gamma$ of $\overline{Y}$ corresponding to a periodic orbit $\gamma \subset P$. The dynamics on $\mathbb{T}_\gamma$ is given by the suspension of a circle diffeomorphism induced by the linearized return map of $\gamma$. This implies that while there may be several distinct invariant measures supported on $\mathbb{T}_\gamma$, they all induce the same asymptotic cycle and in particular have the same pairing with $z_n$. For a formula for this pairing in terms of the period and rotation number of $\gamma$, see~\cite[Lemma~3.6]{CDHR2024}. It therefore suffices to find one single invariant measure on each boundary torus $\mathbb{T}_\gamma$ of $\overline{Y}$ whose asymptotic cycle pairs positively with $z_n$ for large $n$.

We distinguish two cases. First, assume that $\gamma$ is not isolated in $Q$. Pick a sequence of periodic orbits in $Q\setminus P$ approaching $\gamma$. The uniform bound on their periods implies that some subsequence converges in $\overline{Y}$ to a positive iterate of a periodic orbit $\alpha$ on $\mathbb{T}_\gamma$. The orbits in this subsequence are eventually homologous to that iterate. Since $z_n$ pairs positively with every orbit in $Q\setminus P$ for large $n$, it pairs positively with the iterate and hence with $\alpha$ itself. Thus the asymptotic cycle of the ergodic measure supported on $\alpha$ has positive pairing with $z_n$. This finishes the case of non-isolated $\gamma$.

The remaining case is that $\gamma$ is isolated in $Q$. This case can be treated using the following general lemma.

\begin{lemma}
    \label{lem:simple_dynamical_lemma}
Let $\varphi^t$ be a continuous flow on a compact metric space $X$, and let $U\subset X$ be an invariant open set. Assume that points recurrent in both forward and backward time are dense in $U$. (By Poincar\'e recurrence, this holds, for example, if the flow on $U$ preserves a finite Borel measure with full support in $U$.) Let $f:X\to\R$ be continuous and $a\in\R$. Suppose that for every compact $K\subset U$ there is a constant $C_K\ge 0$ such that
\begin{equation*}
 \int_0^L f(\varphi^t (x))\,dt\ \ge\ aL-C_K
 \qquad\text{whenever }L>0\text{ and }x,\varphi^L (x)\in K.
\end{equation*}
Let $D\subset \partial_X U$ be a nonempty closed invariant subset which is relatively open in $\partial_X U$. Then $D$ supports an ergodic invariant probability measure $\mu$ with $\int_X f\,d\mu\ge a$.
\end{lemma}

\begin{proof}
After replacing $f$ by $f-a$ we may assume that $a = 0$.

Our strategy is to show that there exist arbitrarily long flow line segments in $U$ which stay arbitrarily close to $D$ and on which the integral of $f$ can be controlled. The desired measure $\mu$ on $D$ is obtained as a suitable ergodic component of the limiting invariant measure of such flow line segments.

More precisely, fix a small open neighborhood $W$ of $D$, a large time $L>0$, and a small constant $\varepsilon >0$. We claim that there exists a flow line segment $(\varphi^t(x))_{t \in [0,T]}$ in $\overline{W}\cap U$ of length $T\geq L$ such that
\begin{equation*}
    \frac{1}{T} \int_0^T f(\varphi^t(x)) \, dt \geq - \varepsilon.
\end{equation*}
The lemma is an immediate consequence of this claim. Indeed, choose a decreasing sequence of open neighborhoods of $D$ whose closures have intersection $D$, and let $L$ tend to $\infty$ and $\varepsilon$ tend to zero. Then the sequence of empirical measures of the flow line segments from our claim contains a subsequence converging to an invariant probability measure $\tilde{\mu}$ supported on $D$ and satisfying $\int f d\tilde{\mu} \geq 0$. This implies that $\tilde{\mu}$ must have an ergodic component $\mu$ with $\int fd\mu \geq 0$.

It remains to prove the claim. Suppose first that there exists a forward recurrent point $x \in W\cap U$ whose entire forward orbit stays in $W$. Pick a sequence of return times $T_n \to +\infty$ with $\varphi^{T_n}(x) \to x$. By the hypothesis of the lemma, there exists a constant $C>0$ such that
\begin{equation*}
    \int_0^{T_n} f(\varphi^t(x)) \, dt \geq -C.
\end{equation*}
Now simply pick $n$ large enough that $T_n \geq L$ and $C/T_n \leq \varepsilon$.

An analogous argument works in the case that there exists a backward recurrent point $x\in W\cap U$ whose entire backward orbit stays in $W$.

Assume now that $W \cap U$ contains no forward recurrent point with forward orbit contained in $W$ and no backward recurrent point with backward orbit contained in $W$. Since $D$ is relatively open in $\partial_X U$, we may assume that $\partial_X W \cap \partial_X U = \emptyset$ after possibly shrinking $W$. Then $K \coloneqq \partial_XW \cap U$ is a compact subset of $U$. Since $D$ is invariant, we can pick an open neighborhood $W'\subset W$ of $D$ with the property that any forward or backward flow line segment of length $\max\{L,C_K/\varepsilon\}$ starting in $W'$ stays in $W$. Since $W'$ is a neighborhood of $D\subset\partial_X U$, it meets $U$. By the density assumption, choose $x\in W'\cap U$ which is both forward and backward recurrent. Its orbit must leave $W$ in both time directions. Let $t_-<0<t_+$ be the first exit times from $W$ in backward and forward time, respectively. Both endpoints $\varphi^{t_-}(x)$ and $\varphi^{t_+}(x)$ lie in $K=\partial_X W\cap U$, and the segment between them lies in $\overline{W}\cap U$. By our choice of $W'$, its length $T=t_+-t_-$ is at least $\max\{L,C_K/\varepsilon\}$. Setting $y=\varphi^{t_-}(x)$ and using the hypothesis of the lemma, we obtain
\begin{equation*}
    \frac{1}{T} \int_0^T f(\varphi^t(y)) \, dt \geq -\frac{C_K}{T} \geq -\varepsilon.
\end{equation*}
This concludes the proof of the claim and hence of the lemma.
\end{proof}

We are now ready to finish the proof of Theorem~\ref{thm:main}. Choose $n$ large enough that $z_n|_U=z_U$ and $z_n$ pairs positively with every periodic orbit in $Q\setminus P$. Let $\zeta$ be a closed $1$-form on $\overline{Y}$ representing $z_n$. Set $f \coloneqq \zeta(\overline{R})$, where $\overline{R}$ is the lifted Reeb vector field on $\overline{Y}$. Then the pairing $\langle c_\mu, z_n\rangle$ for an invariant measure $\mu$ is given by $\int f d\mu$.

Let us check that $f$ satisfies the hypothesis of Lemma~\ref{lem:simple_dynamical_lemma} with $a = 1$. Let $K \subset U$ be a compact subset. Then there exists a constant $C>0$ such that any two points in a sufficiently small neighborhood of $K$ which lie in the same path component of $U$ can be connected by an arc $\delta \subset U$ such that
\begin{equation}
    \label{eq:bound_delta_a}
    \Big|\int_\delta \zeta\Big| < C.
\end{equation}
Using properness of $\pi_Y(\mathcal C \cap (\R\times U))$ in $U$, we can further arrange the bound
\begin{equation}
    \label{eq:bound_delta_b}
    |\delta \cdot \pi_Y(\mathcal C \cap (\R\times U))| < C
\end{equation} 
on the signed intersection count whenever the endpoints of $\delta$ are disjoint from $\pi_Y(\mathcal C \cap (\R\times U))$.

Now consider a flow line segment $\beta$ of length $L$ starting at $x \in K$ and ending at $\varphi^L(x) \in K$. After possibly slightly flowing $x$ forward we may assume that the endpoints of $\beta$ are disjoint from $\pi_Y(\mathcal C \cap (\R\times U))$. Let $\delta$ be an arc joining the two endpoints of $\beta$ and satisfying estimates~\eqref{eq:bound_delta_a} and~\eqref{eq:bound_delta_b}. Let $\ell$ be the loop obtained by concatenating $\beta$ and $\delta$.

The pairing $\langle\ell, z_n\rangle$ can be computed in two different ways. On the one hand, we have
\begin{equation*}
    \langle \ell, z_n \rangle = \int_\ell \zeta = \int_0^L f(\varphi^t(x)) \,dt + \int_\delta \zeta.
\end{equation*}
On the other hand, we have
\begin{equation*}
    \langle \ell, z_n \rangle = \langle \ell, z_U \rangle = \ell \cdot \pi_Y(\mathcal C \cap (\R\times U)) = \beta \cdot \pi_Y(\mathcal C \cap (\R\times U)) + \delta \cdot \pi_Y(\mathcal C \cap (\R\times U)).
\end{equation*}
As above, each of the $\lfloor L\rfloor$ disjoint open unit intervals $(j,j+1)$ in the time parameter of $\beta$, $0\leq j<\lfloor L\rfloor$, contributes at least one positive intersection. Hence
\begin{equation*}
    \beta \cdot \pi_Y(\mathcal C \cap (\R\times U)) \geq \lfloor L \rfloor.
\end{equation*}
Combining the above identities and estimates, we deduce that
\begin{equation*}
    \int_0^L f(\varphi^t(x)) \, dt \geq L - 2C - 1.
\end{equation*}
Since $C$ depends only on $K$, this proves the required estimate. As $\gamma$ is isolated in $Q$, the torus $\mathbb{T}_\gamma$ has a collar whose interior lies in $U$, so $\mathbb{T}_\gamma$ is relatively open in $\partial_{\overline{Y}}U$. Lemma~\ref{lem:simple_dynamical_lemma} with $D=\mathbb{T}_\gamma$ therefore gives an ergodic invariant probability measure $\mu$ supported on $\mathbb{T}_\gamma$ with $\int f\,d\mu\ge 1$. In particular $z_n$ pairs positively with the asymptotic cycle of $\mu$. This concludes the proof of Theorem~\ref{thm:main}.\qed

\section{The three-body problem}
\label{sec:three_body_problem}

We now give the promised proof of Theorem~\ref{thm:3body}.

\begin{proof}

By Theorem~\ref{thm:main}, it suffices to show that all such energy levels are contact.  This was previously known below the first critical value and slightly above it \cite{AFvKP2012}; very recent works \cite{KR2026,LS2026} extended this to all regular energy levels below the second critical value in the equal mass case and for sufficiently small mass ratios, respectively.  We can prove this very efficiently as follows.  Fix a connected compact regular energy level.

{\em Step 1.  Before regularization.}

Recall the setup of the problem.  Choose the standard rotating coordinates $(x,y)$, with $p = (p_x,p_y)$ the canonical momentum coordinates, $m_i$ the two masses and $r_i$  the distance to the two primaries.  The Hamiltonian (with collisions removed) is 
\[ H = \frac{1}{2} |p|^2 + y p_x - x p_y - \sum_i \frac{m_i}{r_i}.\]
The symplectic form is $d p_x \wedge dx + d p_y \wedge dy. $

Now consider $\lambda = p_x dx - y dp_y$.  This is one of the primitives in the family considered in \cite[\S7.1]{AFvKP2012}.  One computes that
\begin{equation}
\label{eqn:bound} 
\lambda(X_H) = (p_x + y)^2 + y^2(S-1),
\end{equation}
where $S = \sum_i \frac{m_i}{r_i^3}.$  We claim that for the hypersurfaces we are considering, $S > 1$.  Deferring the proof for a moment, we note that this implies that 
\begin{equation}
\label{eqn:key}
\int_\gamma \lambda > 0
\end{equation}
for any integral curve $\gamma$ of positive length.
Indeed, assume $S > 1$; then the above integrand is nonnegative; moreover,
if the right hand side of \eqref{eqn:bound} is zero on an interval, one computes that by the integral curve equation $(x,y,p_x,p_y)$ are all constant, contradicting the fact that the energy level is regular.

To see that $S > 1$, it is convenient to rewrite $H$ in terms of the potential $U = -\frac{1}{2}(x^2 + y^2) - \sum_i \frac{m_i}{r_i}:$ 
\[ H = \frac{1}{2}((p_x + y)^2 + (p_y - x)^2) + U.\]
Then, $\partial_y U = y(S-1)$. So if $S \le 1$, then $U$ and $S$ decrease as $|y|$ increases, contradicting the fact that the projection of our component to the $(x,y)$ plane is bounded.

The idea now is to argue that the hypersurfaces are contact by averaging, but first we must address the regularization which is the content of the next and final step.

{\em Step 2.} The one-form $\lambda$ need not extend smoothly across regularization of collisions.  However, we claim that we can find $F$ such that $\lambda_0 = \lambda + dF$ does extend smoothly, with $F$ extending continuously.  Assuming this for the moment, we first show why this allows us to complete the proof by averaging.  

As is standard, a conformal rescaling of $X_H$ extends across the regularization as a smooth nonzero vector field, whose flow hits the collisions at discrete times; let $\varphi$ denote its time-one map. For each point $z$ on the regularized energy hypersurface, let $\gamma$ denote the time-one flow line segment of the regularized flow starting at $z$. Define
\begin{equation*}
A(z) \coloneqq \int_\gamma \lambda_0 + F(z) - F(\varphi(z)).
\end{equation*}
If $\gamma$ avoids collisions, then $A(z)$ is precisely the $\lambda$-action of $\gamma$, since $\lambda = \lambda_0 - dF$ away from collisions. More generally, subdividing $\gamma$ at its finitely many collision times,
we see by continuity of $F$ that $A(z)$ is the sum of the $\lambda$-actions of the resulting segments. Thus $A(z)>0$ by~\eqref{eqn:key}.

Now consider the $\lambda_0$-action $\mathcal{A}_{\lambda_0}$ of a path.  We observe that on a time-$N$ integral curve $\gamma'$, we have the telescoping sum 
\[ \mathcal{A}_{\lambda_0}(\gamma') = \sum^{N-1}_{j=0} A(\varphi^j z) + F(\varphi^N(z)) - F(z).\]
By compactness, $A$ has a positive lower bound on the compact regularized energy hypersurface and so there exists $N$ such that the $\lambda_0$-action of any length $N$ integral curve is positive.  Thus the hypersurface is contact by a standard averaging argument (cf.~\cite[Thm.~5.2]{McDuff1987} and \cite[Lemma~5.2]{CFP2010}).

It remains to show the existence of the claimed function $F$.   Fix a primary and let $Q$ denote the recentered $(x,y)$ coordinates so that the primary is at the origin.   
Recall the Moser regularization coordinates \cite{Moser1970,CFvK2017}
\[ \xi = \frac{p}{|p|^2} \quad \quad \eta = 2p(p \cdot Q) - |p|^2Q.\]
Then, as is well-known, the tautological one-form $- Q \cdot dp$ extends smoothly as $\eta \cdot d \xi$.  Thus, we can take $F = - \chi(Q) Q_x p_x,$ where $\chi$ is some cutoff function, equal to $1$ near $0$.  Then $F$ extends by $0$, since $|F| \le |\xi||\eta|$ and $|\xi|$ is zero on the collision circle.   The same argument works for the other primary, and then one can add the two functions, ensuring by choosing the cutoffs appropriately that their supports are disjoint.

\end{proof}

\end{document}